\documentclass[11pt,oneside]{amsart}

\usepackage{iftex}
\ifPDFTeX
  \usepackage[T1]{fontenc}
\fi
\usepackage{libertinus}
\ifPDFTeX
  \usepackage{amssymb}
\fi
\usepackage[margin=1in]{geometry}
\usepackage{enumitem,microtype,xurl}
\usepackage[colorlinks,allcolors=red]{hyperref}
\hypersetup{
  pdftitle={Failure of Compact Generation for D-Modules on the
  Stack of G-Bundles with Principal Level Structure},
  pdfauthor={Rudrendra Kashyap}
}

\AtBeginDocument{%
  \setlength{\abovedisplayskip}{5pt plus 2pt minus 2pt}%
  \setlength{\belowdisplayskip}{5pt plus 2pt minus 2pt}%
}

\newtheorem{theorem}{Theorem}[section]
\newtheorem{lemma}[theorem]{Lemma}
\newtheorem{proposition}[theorem]{Proposition}
\newtheorem{corollary}[theorem]{Corollary}
\theoremstyle{definition}
\newtheorem{definition}[theorem]{Definition}
\theoremstyle{remark}

\numberwithin{equation}{section}

\DeclareMathOperator{\Bun}{Bun}
\DeclareMathOperator{\Ad}{Ad}
\DeclareMathOperator{\Lie}{Lie}
\DeclareMathOperator{\Hom}{Hom}
\DeclareMathOperator{\ind}{ind}
\DeclareMathOperator{\oblv}{oblv}
\DeclareMathOperator{\codim}{codim}
\DeclareMathOperator{\gr}{gr}
\DeclareMathOperator{\ord}{ord}
\DeclareMathOperator{\Sym}{Sym}
\DeclareMathOperator{\rk}{rk}
\DeclareMathOperator{\colim}{colim}
\DeclareMathOperator{\Res}{Res}

\newcommand{\DM}{\operatorname{D\text{-}mod}}
\newcommand{\OO}{\mathcal O}
\newcommand{\cD}{\mathcal D}
\newcommand{\cC}{\mathcal C}
\newcommand{\cH}{\mathcal H}
\newcommand{\DD}{\mathbb D}
\newcommand{\CC}{\mathbb C}

\newcommand{\A}{\mathbb A}
\newcommand{\Gm}{\mathbb G_m}

\newcommand{\GL}{\mathrm{GL}}
\newcommand{\g}{\mathfrak g}
\newcommand{\ft}{\mathfrak t}
\newcommand{\id}{\mathrm{id}}
\newcommand{\arx}[1]{\href{https://arxiv.org/abs/#1}{\mbox{arXiv:#1}}}
\newcommand{\Ys}{\mathcal Y}
\newcommand{\loc}{\mathsf L}
\newcommand{\dR}{\mathrm{dR}}
\newcommand{\tens}{\otimes}
\newcommand{\ex}{\bigwedge}
\newcommand{\iso}{\simeq}

\title[Failure of compact generation at principal level]
{Failure of Compact Generation for D-Modules on the Stack of\\
\(G\)-Bundles with Principal Level Structure}
\author{Rudrendra Kashyap}
\address{Department of Mathematics, University of Pittsburgh, Pittsburgh, PA, USA}
\date{}
\begin{document}

\begin{abstract}
Let $G$ be a connected reductive group over $\CC$ that is not a torus, and let $X$ be a smooth connected projective complex curve of genus $g$. Let $\Bun_G(X,D)$ be the moduli stack of principal $G$-bundles on $X$ equipped with a trivialization along a nonzero effective divisor $D$.

\noindent We prove that the category of D-modules on $\Bun_G(X,D)$ is neither compactly
generated nor dualizable whenever $2g-2+\deg D>0$. For curves of arbitrary genus, we also prove that the category of D-modules on the moduli scheme of $G$-bundles with full formal level structure at any nonempty finite set of points of $X$ is neither compactly generated nor dualizable.
\end{abstract}

\maketitle

\section{Introduction}

Let $X$ be a smooth connected projective curve of genus $g$ over $\CC$. For a
connected reductive group $G$ over $\CC$, we write $\Bun_G(X)$ for the moduli
stack of principal $G$-bundles on $X$. In \cite[Theorem~0.1.2]{DG}, Drinfeld and
Gaitsgory proved that the DG category of $D$-modules on $\Bun_G(X)$ is compactly
generated. In particular, every object of this category can be expressed as a
filtered colimit of compact objects. For a discussion of compact generation and
its significance, we refer the reader to \cite[\S1]{DG} and \cite[\S0.1]{Nam}. Nam
subsequently extended this result to the moduli stack of $G$-bundles with Iwahori
level structure at finitely many points of $X$
\cite[Theorems~0.2.3 and~0.2.5]{Nam}. In his 2026 ICM address, Gaitsgory asked
whether the DG category of D-modules on the moduli stack of $G$-bundles with full
level structure at a nonempty finite set of points is compactly generated or
dualizable \cite[\S4.1.2]{Gai}. For D-modules on this scheme of infinite type, we
use $D^!$ \cite[\S2.3]{Ras}. In this paper, we answer both
questions in the negative for every connected reductive group $G$ that is not a
torus (Corollary~\ref{formallevel}).

Let $D=\sum_{i=1}^r n_i x_i$ be a nonzero effective divisor on $X$, where the
$x_i$ are distinct points and $n_i\geq 1$. Put $d=\deg D$.

A \emph{principal level structure} along $D$ on a $G$-bundle $E$ on $X$ is a
trivialization $\phi:E|_D\xrightarrow{\sim}G\times D.$ We also refer to $\phi$ as
a \emph{frame} along $D$. We denote by $\Bun_G(X,D)$ the moduli stack of such
pairs $(E,\phi)$.

Write $\Ys=\Bun_G(X,D)$ and let $Y\subset\Ys$ be the connected component
containing the trivial framed bundle. We write $\DM(Z)$ for the DG category of all
algebraic D-modules on a stack $Z$. By a DG category we mean a presentable
$\CC$-linear stable $\infty$-category.

\begin{definition}
An object $C$ of a DG category $\cC$ is \emph{compact} if
$\operatorname{RHom}_{\cC}(C,-)$ commutes with filtered colimits. We call $\cC$
\emph{compactly generated} if a set of compact objects generates $\cC$ under
colimits and shifts. We denote the full subcategory of compact objects by $\cC^c$
\cite[\S1.2]{DG}.

A DG category $\cC$ is \emph{dualizable} if there exist a DG category $\cC^\vee$
and $\CC$-linear colimit-preserving functors
\[
  \mathrm{ev}:\cC^\vee\otimes\cC\longrightarrow
  \operatorname{Vect}_{\CC},
  \qquad
  \mathrm{coev}:\operatorname{Vect}_{\CC}\longrightarrow
  \cC\otimes\cC^\vee
\]
satisfying the triangle identities. Here $\operatorname{Vect}_{\CC}$ denotes the
DG category of complexes of $\CC$-vector spaces \cite[\S4.1]{Fin}.
\end{definition}

We adopt the conventions on algebraic stacks of \cite[\S\S0.6.2--0.6.3]{DG}. An
algebraic stack $Z$ is \emph{locally QCA} if it has affine stabilizers and
\emph{QCA} if it is also quasi-compact \cite[Definition~2.2.2]{DG}.

Our main theorem is the following.

\begin{theorem}\label{main}
Suppose that $G^{\mathrm{der}}\ne 1$ and $2g-2+d>0$. Then $\DM(Y)$ and $\DM(\Ys)$
are neither compactly generated nor dualizable.
\end{theorem}

\smallskip
\noindent\emph{Remark.}
A locally QCA stack $Z$ is \emph{truncatable} if it admits a cover by
quasi-compact open substacks $j:U\hookrightarrow Z$ for which the restriction
functor $j^*:\DM(Z)\to\DM(U)$ admits a left adjoint $j_!$
\cite[\S3.8.5 and Definition~4.1.1]{DG}. Since truncatability implies compact
generation \cite[Proposition~4.1.6]{DG}, neither $Y$ nor $\Ys$ is truncatable
under the hypotheses of Theorem~\ref{main}.

Arkhipov and Gaitsgory raised analogous questions for twisted D-modules at finite
level \cite[\S3.2.1]{AG}.

It is instructive to compare Theorem~\ref{main} with Nam's result
\cite[Theorem~0.2.3]{Nam}. While compact generation holds for bundles equipped
with a Borel reduction at a single point, it fails for bundles equipped with a
trivialization at that point whenever $g\geq 1$ and $G$ is not a torus.

\subsection{Strategy of the proof}

We construct a nonzero colimit-preserving functor out of $\DM(Y)$ that vanishes on
every compact object. If $\DM(Y)$ were compactly generated, such a functor would
necessarily vanish identically.

Choose a nonempty affine open subscheme $j_U:U\hookrightarrow Y$ as in
Lemma~\ref{affineopen}. Let $R_U=\Gamma(U,\cD_U)$ and let $Q_U$ be its division
ring of fractions (Lemma~\ref{orelocalization}). For $M\in\DM(Y)$, we regard
$M|_U$ as a left D-module and set $ \loc_U(M)=Q_U\tens_{R_U}R\Gamma(U,M|_U).$

We call $\dim_{Q_U}H^j\loc_U(M)$ the \emph{differential rank} of $M$ in degree
$j$. For example, $j_{U,*}\cD_U$ has differential rank one in degree zero. If
$\dim U>0$, then $j_{U,*}\OO_U$ has differential rank zero in every degree, since
a nonzero vector field on $U$ annihilates the generator $1$ of $\OO_U$.

\begin{theorem}\label{rankmain}
Under the hypotheses of Theorem~\ref{main}, every compact object of $\DM(Y)$ has
zero differential rank in all degrees.
\end{theorem}

Since $\loc_U$ preserves colimits and $\loc_U(j_{U,*}\cD_U)\simeq Q_U\ne0$,
Theorem~\ref{rankmain} implies that $\DM(Y)$ is not compactly generated.

We briefly outline the proof of Theorem~\ref{rankmain}. Suppose that $C\in\DM(Y)$
is compact and $\loc_U(C)\ne0$. By Lemma~\ref{compactvanishing}, there exists a
bounded open $Z_0\supseteq U$ such that, for every bounded open $Z\supseteq Z_0$,
the Verdier dual $M=\DD_Z(C|_Z)$ has vanishing extraordinary restriction to
$Z\setminus Z_0$. Moreover, $\loc_U(M)\ne0$ by Lemma~\ref{localdual}.

In Section~\ref{chart}, we construct a family of split $G$-bundles in
$Z\setminus Z_0$ for a suitable choice of $Z$. Applying Lemma~\ref{detect} to
$\id_M$, we obtain a morphism $f$ between induced D-modules on $Z$ that factors
through a shift of $M$ and satisfies $H^0\loc_U(f)\ne0$. Since the extraordinary
pullback of $M$ to this family vanishes, so does that of $f$. However, using the
Spencer complex of Section~\ref{symbols}, we show that this pullback induces a
nonzero map on cohomology after localization (Proposition~\ref{faith}), a
contradiction.

We complete the proof of Theorem~\ref{rankmain} in \S\ref{sec:compactproof}. In
\S\ref{sec:dualproof}, we show that $H^j\loc_U$ annihilates every composite of two
compact morphisms for all $j$. We use this stronger vanishing result to deduce the
failure of dualizability.

\section{Differential rank and induced D-modules}\label{rank}

\subsection{Bounded open substacks and compact objects}

Let $G_D=\Res_{D/\CC}(G\times D)$. The forgetful morphism
$p:\Ys\longrightarrow\Bun_G(X)$ is a $G_D$-torsor and hence is smooth and affine
(see \cite[Proposition~5.0.10]{W} applied to each $n_i x_i$). The group $G_D$ is
connected since the kernel of the reduction map $G_D\to G^r$ is an iterated
extension of vector groups. Thus $p$ induces a bijection on connected components,
which are indexed by the cocharacter lattice modulo the coroot lattice
\cite[Remark~7.2.4]{DG}.

The stack $\Bun_G(X)$ is smooth over $\CC$ with affine diagonal of finite
presentation \cite[Theorem~1.0.1 and Proposition~6.0.18]{W}. Since $p$ is smooth
and affine, the same holds for $\Ys$. In particular, $Y$ is smooth and connected,
hence irreducible.

\begin{lemma}\label{affineopen}
The stabilizers of $\Ys$ are unipotent. Moreover, $Y$ contains a dense
affine open subscheme.
\end{lemma}

\begin{proof}
Choose a faithful representation $G\hookrightarrow\GL(V)$. For a geometric point
$(E,\phi)$ of $\Ys$, let $E_V$ denote the associated vector bundle and put
$ A_E=H^0(X,\mathcal{E}nd(E_V)(-D)).$

Since every automorphism of $(E,\phi)$ restricts to the identity along $D$, the
stabilizer of $(E,\phi)$ embeds into $1+A_E$. As $D$ is nonzero and
effective, we have
\[
  A_E^m\subseteq H^0(X,\mathcal{E}nd(E_V)(-mD))=0
\]
for all sufficiently large $m$. The filtration of $1+A_E$ by the subgroups
$1+A_E^i$ has successive quotients isomorphic to the additive groups of
$A_E^i/A_E^{i+1}$. Hence $1+A_E$ is unipotent, and so is the
stabilizer of $(E,\phi)$.

For the trivial framed bundle, $A_E=0$. By upper semicontinuity, this equality
holds on a nonempty open substack of $Y$. The geometric stabilizers on this open
substack are therefore trivial. Consequently, the inertia morphism is unramified,
and its identity section is a surjective open immersion, hence an isomorphism. It
follows from \cite[04SZ]{Stacks} that this open substack is an algebraic space.
Since it is quasi-separated, it contains a dense open subscheme by
\cite[06NH]{Stacks}. As $Y$ is irreducible, every nonempty affine open subscheme
of the latter is dense in $Y$.
\end{proof}

From now on, we fix a nonempty affine open subscheme $U\subset Y$ as in
Lemma~\ref{affineopen}.

An open substack $Z\subseteq Y$ is called \emph{bounded} if $Z=p^{-1}(V)$ for some
quasi-compact open substack $V\subseteq\Bun_G(X)$.

\begin{lemma}\label{boundedopens}
\begin{enumerate}[label=(\arabic*),leftmargin=2em]
\item Every bounded open substack of $Y$ is QCA.

\item Every quasi-compact open substack of $Y$ is contained in a bounded one.

\item The stack $Y$ admits an increasing sequence of bounded open substacks
\[
  Z_1\subseteq Z_2\subseteq\cdots\subseteq Y
\]
that is cofinal among its quasi-compact open substacks.
\end{enumerate}
\end{lemma}

\begin{proof}
Since $p$ is affine, every bounded open substack of $Y$ is quasi-compact. Its
stabilizers are affine by Lemma~\ref{affineopen}, proving~(1).

To prove (2) and (3), it suffices to construct an increasing cover of $Y$ by
bounded open substacks.

Let $2\rho^\vee$ denote the sum of the positive coroots. For $n\geq 1$, let
$V_n\subseteq p(Y)$ be the open substack of bundles of Harder--Narasimhan type at
most $2n\rho^\vee$. Each $V_n$ is quasi-compact by
\cite[Proposition~7.3.5 and Corollary~7.4.5]{DG}.

Since $p(Y)$ is the connected component of $\Bun_G(X)$ containing the trivial
bundle, every Harder--Narasimhan type $\lambda$ occurring in $p(Y)$ is a linear
combination of the simple coroots with rational coefficients. Since the
coefficients of $2\rho^\vee$ in this basis are all strictly positive, we have
$\lambda\leq 2n\rho^\vee$ for all sufficiently large $n$.

Thus the bounded open substacks $Z_n=p^{-1}(V_n)$ form an increasing cover of $Y$.
By quasi-compactness, every quasi-compact open substack of $Y$ is
contained in some $Z_n$.
\end{proof}

We write $f^!$ for extraordinary pullback and $f_*=f_{\dR,*}$ for ordinary de Rham
direct image. A functor is called \emph{continuous} if it preserves colimits.

For a bounded open $Z\subset Y$, the category $\DM(Z)$ is compactly generated. Its
compact objects are coherent, and Verdier duality defines a contravariant
equivalence on $\DM(Z)^c$
\cite[Lemma~7.3.3, Theorem~8.1.1 and Corollary~8.4.2]{Fin}. Moreover, restriction
to a quasi-compact open substack preserves compactness, since its right adjoint is
continuous \cite[\S2.3.4]{DG}.

\begin{lemma}\label{compactvanishing}
Let $C\in\DM(Y)^c$. There exists a bounded open substack $Z_0\subseteq Y$
containing $U$ such that, for every bounded open substack $Z$ with
$Z_0\subseteq Z\subseteq Y$, we have
\begin{equation}\label{dualzero}
  \DD_Z(C|_Z)\simeq j_*\DD_{Z_0}(C|_{Z_0}),
\end{equation}
where $j:Z_0\hookrightarrow Z$ is the inclusion. In particular, if $f:S\to Z$
factors through the reduced closed complement of $Z_0$ in $Z$, then
$f^!\DD_Z(C|_Z)\simeq 0.$
\end{lemma}

\begin{proof}
By \cite[Proposition~2.3.7 and Remark~2.3.8]{DG}, there exists a quasi-compact
open immersion $k:W\hookrightarrow Y$ such that $k_!(C|_W)$ is defined and
$C\simeq k_!(C|_W).$ By Lemma~\ref{boundedopens}, we may choose a bounded open
$Z_0$ containing $W\cup U$. If $N\in\DM(Y)$ is supported on $Y\setminus Z_0$, then
$k^*N=0$. Hence, by adjunction,
$\operatorname{RHom}(C,N) \simeq \operatorname{RHom}(C|_W,k^*N)=0.$ It follows
from \cite[Lemma~2.3.10, $(2)\Rightarrow(3)$]{DG} that, for every bounded open
$Z\supseteq Z_0$, we have
\[
  C|_Z\simeq j_!(C|_{Z_0}),
  \qquad j:Z_0\hookrightarrow Z.
\]

For any compact object $P\in\DM(Z)$, Verdier duality and adjunction give
\[
  \begin{aligned}
    \operatorname{RHom}(P,\DD_Z(C|_Z))
    &\simeq \operatorname{RHom}(C|_Z,\DD_Z P)\\
    &\simeq \operatorname{RHom}(C|_{Z_0},j^*\DD_Z P)\\
    &\simeq \operatorname{RHom}
    (j^*P,\DD_{Z_0}(C|_{Z_0}))\\
    &\simeq \operatorname{RHom}
    (P,j_*\DD_{Z_0}(C|_{Z_0})).
  \end{aligned}
\]
The third equivalence uses the compatibility of Verdier duality with restriction
to an open substack \cite[\S7.3.4]{Fin}. Since $\DM(Z)$ is compactly generated,
these natural equivalences for compact $P$ yield \eqref{dualzero} by the
restricted Yoneda lemma.

Let $i:Z\setminus Z_0\hookrightarrow Z$ be the complementary closed immersion.
Applying $i^!$ to \eqref{dualzero} and using $i^!j_*=0$, we obtain
$i^!\DD_Z(C|_Z)=0$. The last assertion follows by functoriality
of extraordinary pullback.
\end{proof}

\subsection{Localization and duality}

Recall that $R_U=\Gamma(U,\cD_U)$. We first show that we can shrink $U$ without
changing the localization.

\begin{lemma}\label{orelocalization}
The ring $R_U$ is a left and right Noetherian domain. It admits a division ring of
fractions $Q_U$, which is flat as both a left and a right $R_U$-module. Moreover,
for every nonempty affine open subscheme $U'\subseteq U$, there are canonical
identifications
\[
  Q_{U'}\iso Q_U,\qquad
  \loc_{U'}(M)\iso\loc_U(M)
\]
for every $M\in\DM(Y)$.
\end{lemma}

\begin{proof}
The order filtration on $R_U$ gives $\gr R_U\iso\Gamma(U,\Sym T_U).$ Since $U$ is
smooth, affine and irreducible, the associated graded ring is a Noetherian domain.
Consequently, $R_U$ is a left and right Noetherian domain. The existence and
flatness of $Q_U$ follow from \cite[Lemma~1.3 and Proposition~1.4(b)]{Bell},
applied to $R_U$ and its opposite ring.

It suffices to consider a nonempty principal open $U_f$, since every nonempty
affine open $U'\subseteq U$ contains such an open, which is also principal in
$U'$. Put $A_U=\Gamma(U,\OO_U)$. By quasi-coherence,
\[
  R_{U_f}\iso (A_U)_f\tens_{A_U}R_U
\]
as right $R_U$-modules. In particular, every element of $R_{U_f}$ is of the form
$f^{-n}P$ for some $P\in R_U$ and $n\geq0$. Since $f$ is invertible in $Q_U$,
restriction induces an isomorphism $Q_U\iso Q_{U_f}$.

Moreover, extension of scalars from $R_U$ to $R_{U_f}$ is exact and agrees with
localization at $f$ on the underlying $A_U$-modules. Hence
$R\Gamma(U_f,M|_{U_f}) \simeq R_{U_f}\tens_{R_U}R\Gamma(U,M|_U).$ Tensoring with
$Q_{U_f}$ over $R_{U_f}$ gives the desired identification.
\end{proof}

Since $U$ is affine, $R\Gamma(U,-)$ preserves colimits, as do restriction and
extension of scalars. Hence $\loc_U$ is continuous.

On smooth schemes, we pass from right to left D-modules by tensoring with the
inverse canonical line bundle, without a cohomological shift. For a morphism
$f:S\to T$ between smooth equidimensional schemes, $f^!$ is the derived inverse
image of left D-modules shifted by $[\dim S-\dim T]$
\cite[\S2.4, Proposition~4.4.2 and Remark~5.5.6]{GR}.

Let $Z\subset Y$ be a bounded open containing $U$, and put $b=\dim Z=\dim U$. We
also write $\loc_U$ for the localization functor on $\DM(Z)$.

\begin{lemma}\label{localdual}
Fix a trivialization of the canonical line bundle of $U$ at its generic point. For
every $P\in\DM(Z)^c$ and $j\in\mathbb Z$, there is a natural isomorphism
of left $Q_U$-modules
\begin{equation}\label{pair}
  H^j\loc_U((\DD_Z P)[-b])
  \iso
  \Hom_{Q_U}(H^{-j}\loc_U(P),Q_U).
\end{equation}
On the right, we use transposition with respect to the chosen trivialization to
obtain a left $Q_U$-module. In particular, if a morphism between compact objects
acts nontrivially on localized cohomology, then so does its Verdier dual.
\end{lemma}

\begin{proof}
Put $A=P|_U$. Since restriction preserves compactness and commutes with Verdier
duality, $R\Gamma(U,A)$ is a perfect complex of left $R_U$-modules and
$(\DD_Z P)|_U\iso\DD_U A$.

Since pullback along the diagonal contributes a shift of $[-b]$, the pairing in
\cite[(5.14)]{Fin} gives
\[
  \operatorname{RHom}_{\DM(U)}(\DD_U A,B)
  \iso \Gamma_{\dR}(U,A\tens_{\OO_U}^{\mathbf L}B)[-b]
\]
for every bounded complex $B$ of left D-modules with coherent cohomology. By
\cite[Proposition~2.6.5 and Corollary~2.6.15]{HTT}, the classical dual of $A$
represents the same functor of $B$. Thus the two dualities agree by
the Yoneda lemma.

By Lemma~\ref{orelocalization}, we may shrink $U$ so that the chosen
trivialization of the canonical bundle extends over $U$. The corresponding
transposition on $R_U$ extends to $Q_U$ and identifies right $Q_U$-modules with
left $Q_U$-modules.

By \cite[Definition~2.6.1 and Lemma~2.6.4]{HTT}, $\DD_U A[-b]$ is computed by
taking the derived dual over $R_U$ and passing to left modules. Since
$R\Gamma(U,A)$ is perfect and $Q_U$ is flat on both sides, dualization commutes
with localization. Hence
\[
  \loc_U((\DD_Z P)[-b])
  \iso
  \operatorname{RHom}_{Q_U}(\loc_U(P),Q_U).
\]
Since duality on finite-dimensional $Q_U$-modules is exact and faithful, taking
cohomology gives \eqref{pair} and the last assertion.
\end{proof}

\subsection{Induced D-modules}

Let $Z\subset Y$ be a bounded open of dimension $b$ with canonical line bundle
$K_Z$. Since $Z$ is smooth, its coherent dualizing complex is $K_Z[b]$. Whenever
we apply $\loc_U$ to an object of $\DM(Z)$, we assume that $U\subseteq Z$.

Recall from \cite[Lemma~6.3.16]{Fin} that the forgetful functor
\[
  \oblv:\DM(Z)\longrightarrow\operatorname{IndCoh}(Z)
\]
admits a left adjoint
\[
  \ind_{\DM(Z)}:\operatorname{IndCoh}(Z)\longrightarrow\DM(Z),
\]
called the induction functor. For a vector bundle $V$ on $Z$, put
\[
  J_Z(V)=\ind_{\DM(Z)}(K_Z\tens V).
\]
The factor $K_Z$ ensures that, on a smooth scheme, $J_Z(V)$ corresponds to the
left D-module $\cD_Z\tens_{\OO_Z}V$.

\begin{lemma}\label{induceddual}
For every vector bundle $V$ on $Z$, the object $J_Z(V)$ is compact, and there is a
natural isomorphism
\begin{equation}\label{inddual}
  \DD_Z J_Z(V)\iso J_Z(K_Z^{-1}\tens V^\vee)[b].
\end{equation}
\end{lemma}

\begin{proof}
The stack $Z$ is QCA by Lemma~\ref{boundedopens}. Since $K_Z\tens V$ is coherent,
$J_Z(V)$ is compact by \cite[Theorem~8.1.1]{Fin}.

By \cite[\S4.4.3]{Fin}, the Serre dual of $K_Z\tens V$ is
$R\mathcal Hom_{\OO_Z}(K_Z\tens V,K_Z[b]) \iso V^\vee[b]$. Since induction
intertwines Serre and Verdier duality \cite[Corollary~7.3.6]{Fin}, we obtain
\[
  \DD_Z J_Z(V)\iso \ind_{\DM(Z)}(V^\vee)[b]
  \iso J_Z(K_Z^{-1}\tens V^\vee)[b].
\]
\end{proof}

We consider only vector bundles on $Z$ pulled back from the open substack
$p(Z)\subset\Bun_G(X)$. Their pullbacks to the chart $W$ constructed in Section~4
are naturally $\Gm$-equivariant. We use this equivariance in Section~5 to
decompose the Spencer complex into weight spaces. This restriction is compatible
with \eqref{inddual}. Indeed, since the $G_D$-torsor $p$ has trivial relative
tangent bundle, we have $K_Z\iso p^*K_{p(Z)}$. Hence $K_Z^{-1}\tens V^\vee$ is
pulled back from $p(Z)$ whenever $V$ is.

To obtain sufficiently many morphisms from these induced D-modules, we first prove
a generation result for quasi-coherent complexes.

\begin{lemma}\label{sheafgeneration}
Let $F$ be a bounded quasi-coherent complex on $Z$. There exists a family of
morphisms $V_i\to F$, where each $V_i$ is a vector bundle pulled back from $p(Z)$,
such that the induced morphism
$\bigoplus_i V_i\longrightarrow\cH^0(F)$ is surjective.
\end{lemma}

\begin{proof}
Choose a faithful representation $G\hookrightarrow\GL_m$. Since $G$ is reductive,
$\GL_m/G$ is affine. Hence $\Bun_G(X)\to\Bun_{\GL_m}(X)$ is affine by
\cite[Lemma~3.2.1]{W}. Since $p(Z)$ is quasi-compact and the associated vector
bundles have fixed rank and degree, the construction in
\cite[Lemmas~4.1.10--4.1.12]{W}, applied after a sufficiently large common twist,
gives a presentation $p(Z)=[Q/H]$, where $H=\GL_l$ and $Q$ is a quasi-projective
scheme admitting an $H$-linearized ample line bundle $L$. Since $p$ is affine, we
obtain a presentation $Z=[Q'/H]$ with $Q'\to Q$ affine.

For simplicity, we continue to denote by $F$ and $L$ their respective pullbacks
along $Q'\to Z$ and $Q'\to Q$. Since $L$ is ample, $Q$ admits a cover by affine
opens of the form $Q_s=\{x\in Q\mid s(x)\ne 0\}$, where $s\in H^0(Q,L^n)$ for some
$n>0$. Since $Q'\to Q$ is affine, the inverse images $Q'_s$ are also affine. By
localization,
$\Gamma(Q'_s,\cH^0(F))\iso \colim_{k\geq 0}H^0R\Gamma(Q',F\tens L^{nk}),$ where
the transition maps are given by multiplication by $s$.

Thus every section of $\cH^0(F)$ over $Q'_s$ is represented by a class in
$H^0R\Gamma(Q',F\tens L^{nk})$ for some $k$. Since the induced action of $H$ on
this cohomology group is locally finite, the $H$-translates of the chosen class
span a finite-dimensional subrepresentation $V_0$. Since $H$ is reductive, taking
$H$-invariants is exact. Thus the inclusion of $V_0$ determines a morphism
$V_0\tens L^{-nk}\to F$ in the bounded derived category of $H$-equivariant
quasi-coherent sheaves on $Q'$.

The source descends to the pullback along $p$ of the vector bundle on $p(Z)=[Q/H]$
defined by $V_0\tens L^{-nk}$. If $v\in V_0$ is the chosen class, then the induced
map on $\cH^0$ sends $v\tens s^{-k}$ to the original section over $Q'_s$. Since
the $Q'_s$ cover $Q'$ and $Q'\to Z$ is faithfully flat, the
desired surjectivity follows.
\end{proof}

\begin{lemma}\label{detect}
Let $q:M\to N$ be a morphism between compact objects of $\DM(Z)$ such that
$H^i\loc_U(q)\ne 0$ for some $i\in\mathbb Z$. Then there exist vector bundles $V$
and $V'$ on $Z$ pulled back from $p(Z)$ and morphisms $J_Z(V)\xrightarrow{\alpha}
M[i] \xrightarrow{q[i]} N[i]\xrightarrow{\beta} J_Z(V')$ such that
$H^0\loc_U(\beta\circ q[i]\circ\alpha)\ne 0$.
\end{lemma}

\begin{proof}
We first show that for every $A\in\DM(Z)^c$, there exist a vector bundle $V$
pulled back from $p(Z)$ and a morphism $J_Z(V)\to A$ inducing a
surjection on $H^0\loc_U$.

Since $Z$ is smooth, the functor
$\Psi_Z:\operatorname{IndCoh}(Z)\to\operatorname{QCoh}(Z)$ is an equivalence by
smooth descent \cite[\S\S3.2.4, 3.2.11--3.2.12]{Fin}. Put
$F=K_Z^{-1}\tens\Psi_Z(\oblv A)$. For a smooth atlas $a:T\to Z$ of finite type and
relative dimension $h$, we have
\[
  a^*F\iso K_T^{-1}\tens\Psi_T(\oblv(a^!A))[-h]
\]
by \cite[(3.12), (3.16) and \S6.1.6]{Fin}. Since $A$ is coherent, the right-hand
side is bounded. Thus $F$ is bounded by faithful flatness of $a$.

By Lemma~\ref{sheafgeneration}, there exists a family of morphisms $V_j\to F$
inducing a surjection $\bigoplus_j V_j\to\cH^0(F)$, where each $V_j$ is pulled
back from $p(Z)$. By adjunction, these correspond to morphisms $J_Z(V_j)\to A$.
Since the adjunction restricts to the usual one on $U$
\cite[\S\S6.3.14--6.3.16]{Fin}, the induced map
$\bigoplus_j\cH^0(J_Z(V_j)|_U) \longrightarrow\cH^0(A|_U)$ is surjective. Taking
global sections on the affine scheme $U$ and extending scalars to $Q_U$ gives a
surjection $\bigoplus_j H^0\loc_U(J_Z(V_j)) \longrightarrow H^0\loc_U(A).$

As in the proof of Lemma~\ref{localdual}, $R\Gamma(U,A|_U)$ is perfect over $R_U$.
Hence $H^0\loc_U(A)$ is finite-dimensional over $Q_U$. We may therefore retain
finitely many summands and take $V$ to be the direct sum of the corresponding
vector bundles. This proves the claim.

Applying the claim to $M[i]$, we obtain a morphism $\alpha:J_Z(V)\to M[i]$ such
that $H^0\loc_U(\alpha)$ is surjective.

Applying the claim to $(\DD_Z(N[i]))[-b]$, we obtain a morphism
$\gamma:J_Z(W)\longrightarrow(\DD_Z(N[i]))[-b]$ such that $H^0\loc_U(\gamma)$ is
surjective. Put $V'=K_Z^{-1}\tens W^\vee$. By biduality and \eqref{inddual}, we
obtain a morphism $\beta=\DD_Z(\gamma)[-b]:N[i]\longrightarrow J_Z(V').$ The
bundle $V'$ is pulled back from $p(Z)$ since $K_Z\iso p^*K_{p(Z)}$. By the
naturality of \eqref{pair}, $H^0\loc_U(\beta)$ is injective.

Since $H^0\loc_U(\alpha)$ is surjective, $H^0\loc_U(q[i])$ is nonzero and
$H^0\loc_U(\beta)$ is injective, we conclude that
\[
  H^0\loc_U(\beta\circ q[i]\circ\alpha)\ne 0.
\]
\end{proof}

\section{Stabilizers and the relative Spencer complex}\label{symbols}

Unless otherwise stated, we assume the hypotheses of Theorem~\ref{main} throughout
\S\S\ref{symbols}--\ref{conclusion}.

In this section, we study the pullback of an induced D-module to a smooth chart of
$Y$ using the relative Spencer complex. To prove that this complex is exact in
negative degrees, we show that its associated graded complex is the Koszul complex
of a regular sequence. For this purpose, we first estimate the codimension of the
loci of framed bundles whose automorphism groups have a prescribed dimension.

For $s\geq 0$, let $Y_s\subseteq Y$ be the locally closed substack parametrizing
framed bundles whose automorphism groups have dimension $s$.

\begin{lemma}\label{good}
The stack $Y$ is \emph{very good} in the sense of Beilinson and Drinfeld
\cite[\S1.1.1]{BD}. In other words, $\codim_Y Y_s>s \; \text{for all } s>0.$
\end{lemma}

\begin{proof}
Put \(K=\omega_X(D)\). Since \(d>0\) and \(2g-2+d>0\), we have
\(\deg K>\max\{0,2g-2\}\). Choose a nondegenerate \(G\)-invariant bilinear form on
\(\g\) to identify \(\Ad(E)\) with its dual. Serre duality then gives
$H^1(X,\Ad(E)\tens K)^\vee \iso H^0(X,\Ad(E)(-D)).$ The right-hand side is the Lie
algebra of \(\operatorname{Aut}(E,\phi)\). By
\cite[Proposition~5.5 and (5.2)]{Ar}, the locus in \(\Bun_G(X)\) where
\(h^1(X,\Ad(E)\tens K)=s\) has codimension strictly greater than \(s\) for
\(s>0\). The inverse image of this locus under the smooth morphism
\(Y\to\Bun_G(X)\) is \(Y_s\), so the same bound holds for \(\codim_Y Y_s\).
\end{proof}

\subsection{The equations on a smooth chart}

Let $Z\subset Y$ be a bounded open substack and let $a:W\to Z$ be a smooth
morphism of relative dimension $h$ from a nonempty smooth irreducible scheme of
finite type. Put $A=T_{W/Z}$.

The groupoid $W\times_Z W\rightrightarrows W$ endows $A$ with a natural Lie
algebroid structure. Let $\rho:A\to T_W$ be the natural map. For a geometric point
$w\in W$, the kernel of $\rho_w$ consists of first-order deformations of the
identity arrow $(w,w,\id_{a(w)})$ with both endpoints fixed. These are precisely
the infinitesimal automorphisms of $a(w)$. Hence
$\ker(\rho_w)\iso\Lie(\operatorname{Aut}(a(w))).$

Let $\pi:T^*W\to W$ be the natural projection. The dual map
$\rho^\vee:T^*W\to A^\vee$ determines a section $\mu$ of $\pi^*A^\vee$ given by
$\mu(w,\zeta)=\zeta\circ\rho_w\in A_w^\vee.$ Let $M\subset T^*W$ be the closed
subscheme defined by $\mu=0$. Thus a pair $(w,\zeta)$ belongs to $M$ if and only
if $\zeta$ vanishes on the image of $\rho_w$.

\begin{lemma}\label{moment}
The scheme $M$ is integral and is locally defined in $T^*W$ by a regular sequence
of length $h$.
\end{lemma}

\begin{proof}
Put $n=\dim W$ and $W_s=W\times_Y Y_s$. For $w\in W_s$, the map $\rho_w$ has rank
$h-s$ since its kernel has dimension $s$. Hence the fiber of $M$ over $w$ has
dimension $n-h+s$.

Since $a$ is smooth and $Y_0$ is dense in $Y$, the open subscheme $W_0$ is dense
in $W$. Over $W_0$, the map $\rho^\vee$ is surjective, so $M|_{W_0}$ is a vector
bundle of rank $n-h$. In particular, it is smooth and irreducible
of dimension $2n-h$.

For $s>0$, smoothness of $a$ and Lemma~\ref{good} give $\codim_W W_s>s$. Thus,
whenever $W_s$ is nonempty, $\dim(M|_{W_s})=\dim W_s+n-h+s<2n-h.$ Since $s\leq h$,
only finitely many strata occur, and hence $\dim(M|_{W\setminus W_0})<2n-h$.

As $M$ is locally defined by $h$ equations in $T^*W$, every irreducible component
has dimension at least $2n-h$ and therefore meets $M|_{W_0}$. Consequently,
$M|_{W_0}$ is dense in $M$, so $M$ is irreducible of codimension $h$ and
generically reduced.

Since $T^*W$ is regular, the $h$ defining equations form a regular sequence. Thus
$M$ is Cohen--Macaulay and has no embedded associated primes. Being generically
reduced, it is reduced and hence integral.
\end{proof}

\subsection{Smooth pullback of induced D-modules}\label{spencer}

Let $V$ be a vector bundle on $Z$. We will show that $a^!J_Z(V)[-h]$ is
represented by the relative Spencer complex $C_V^\bullet$ of left D-modules on
$W$, whose terms are given by
\begin{equation}\label{sp}
  C_V^{-j}=\cD_W\tens_{\OO_W}
  \bigl(\ex^j A\tens a^*V\bigr),
  \qquad 0\leq j\leq h.
\end{equation}

We first construct the complex using right D-modules and then pass to left
D-modules. Let $B=U_{\OO_W}(A)$ be the universal enveloping algebra of the Lie
algebroid $A$. Since every vector field on $W$ defines a differential operator,
the map $\rho:A\to T_W$ extends to a homomorphism of sheaves
of algebras $B\to\cD_W$.

By \cite[\S\S6.3.4--6.3.6]{Fin}, the extraordinary pullback $a^!(K_Z\tens V)$
carries a natural right $B$-module structure. Its underlying complex is
\[
  K_{W/Z}\tens a^*(K_Z\tens V)[h]
  \iso (K_W\tens a^*V)[h]
\]
by \cite[(3.12) and (3.16)]{Fin}. We equip $N=K_W\tens a^*V$ with the resulting
right $B$-module structure.

By the construction of induction in
\cite[Corollary~6.3.8 and \S\S6.3.14--6.3.16]{Fin}, we obtain $a^!J_Z(V)$ by
applying to $N[h]$ the left adjoint to restriction of scalars along $B\to\cD_W$.
This left adjoint is derived extension of scalars. Hence
$a^!J_Z(V)[-h]\iso N\tens_B^{\mathbf L}\cD_W.$

To construct the Spencer resolution of $N$, we first show that $\gr B\iso\Sym A$.
The order filtrations induce homomorphisms
$\Sym A\twoheadrightarrow\gr B \longrightarrow\gr\cD_W\iso\Sym T_W.$ Their
composite is the map $\Sym(\rho)$ induced by $\rho:A\to T_W$. Since $\rho_w$ is
injective for every $w\in W_0$, the map $\Sym(\rho)$ is injective over $W_0$.
Since $W$ is integral and each $\Sym^j A$ is locally free, injectivity over the
dense open $W_0$ implies injectivity as a morphism of sheaves on $W$. Hence the
first map is an isomorphism.

In degree $-j$, the right Spencer complex of $N$ has the term
\[
  N\tens_{\OO_W}\ex^j A\tens_{\OO_W}B,
  \qquad 0\leq j\leq h.
\]
Its augmentation is given by $m\tens P\mapsto mP$. Write
$v=v_1\wedge\cdots\wedge v_j$ and use hats to indicate omitted factors. The
differential is given by
\[
  \begin{aligned}
    d(m\tens v\tens P)
    &=\sum_i(-1)^{i-1}
    \bigl(mv_i\tens v_{\widehat i}\tens P
    -m\tens v_{\widehat i}\tens v_iP\bigr)\\
    &\quad+\sum_{i<k}(-1)^{i+k}
    m\tens([v_i,v_k]\wedge v_{\widehat i\widehat k})
    \tens P.
  \end{aligned}
\]
The Lie algebroid relations imply that $d$ is well-defined and $d^2=0$.

In degree $-j$, we filter the last factor by $F_{n-j}B$. Since $\gr B\iso\Sym A$,
the associated graded complex is the Koszul resolution of $\OO_W$ over $\Sym A$,
tensored over $\OO_W$ with $N$. As $N$ is locally free over $\OO_W$, this
resolution is exact. Hence the Spencer complex is a locally free resolution of $N$
as a right $B$-module.

Extending scalars to $\cD_W$ and passing to left D-modules gives the complex
\eqref{sp} with filtration
\[
  F_n C_V^{-j}
  =F_{n-j}\cD_W\tens_{\OO_W}
  (\ex^j A\tens a^*V).
\]
The bracket and the action on $N$ contribute only terms of order zero.
Transposition changes the sign of the first-order symbols, cancelling the minus
sign in the term involving $v_iP$. Thus, in a local frame $e_1,\ldots,e_h$ of $A$,
the associated graded differential is the Koszul differential for the functions
$\mu_i=\sigma_1(\rho(e_i))$. Hence the associated graded complex is the Koszul
complex of $\mu$ with coefficients in $\pi^*a^*V$.

By Lemma~\ref{moment}, this Koszul complex is exact in negative degrees. We deduce
that $C_V^\bullet$ is exact in negative degrees and that its differentials are
strict. Indeed, suppose that $x$ is a local section in negative degree and that
$dx$ has lower filtration degree than $x$. Then the leading symbol of $x$ is a
cycle and hence a boundary in the associated graded complex. Lifting a preimage of
this symbol and subtracting its differential from $x$ lowers the filtration degree
without changing $dx$. Since the filtration is exhaustive and bounded below, the
assertion follows by induction. In particular,
\[
  \gr H^0(C_V^\bullet)
  \iso\OO_M\tens_{\OO_{T^*W}}\pi^*a^*V.
\]

By strictness, every boundary of order at most $n$ in degree $-j$ locally admits a
preimage in $F_{n+j}C_V^{-j-1}$, that is, of order at most $n-1$. The same bound
holds for cycles in negative degrees by exactness. If $W$ is affine, it also holds
for global sections since taking global sections is exact
on quasi-coherent sheaves.

\section{An opposite Borel chart}\label{chart}

Let $Z_0\subset Y$ be a bounded open substack containing $U$. We need a smooth
chart of $Y$ whose image meets $U$ and contains a family of split bundles outside
$Z_0$. We construct such a chart using reductions to the opposite Borel subgroup.

Fix a Borel subgroup $B\subset G$, a maximal torus $T\subset B$, and the opposite
Borel subgroup $B^-$ with respect to $T$. For a $T$-bundle of degree $\lambda$,
write $L_\beta$ for the line bundle associated with a root $\beta$. Choose
$\lambda$ in the coroot lattice so that
\[
  \langle\alpha,\lambda\rangle>2g-2+d
  \quad\text{for every simple root }\alpha,
  \qquad
  \sum_{\beta>0}h^0(X,L_\beta(-D))>0.
\]
For every positive root $\beta$, the first inequality implies
$\deg L_\beta(-D)>2g-2$ and hence $H^1(X,L_\beta(-D))=0$. By Riemann--Roch, the
second inequality then depends only on the degree $\lambda$ of the $T$-bundle.
Both inequalities hold for all sufficiently large positive multiples of
$2\rho^\vee$, the sum of the positive coroots.

Let $E_T$ be a framed $T$-bundle of degree $\lambda$, and let $E_G$ be the split
framed $G$-bundle obtained by extending the structure group along
$T\hookrightarrow G$. Since $\lambda$ lies in the coroot lattice, $E_G$ belongs to
$Y$. Moreover, since $\lambda$ is strictly dominant, the induced $B$-reduction of
$E_G$ is its canonical Harder--Narasimhan reduction, and hence $E_G$ has
Harder--Narasimhan type $\lambda$. By \cite[Lemma~7.4.9(iii)]{DG}, the
Harder--Narasimhan types occurring in $Z_0$ are bounded. We may therefore choose
$\lambda$ to be a sufficiently large positive multiple of $2\rho^\vee$ so that
every such $E_G$ lies outside $Z_0$.

Let $S$ be a nonempty affine open subscheme of the moduli scheme of $T$-bundles of
degree $\lambda$ framed along $D$. A choice of basis of the character lattice of
$T$ identifies this moduli scheme with a product of $\rk G$ rigidified Picard
schemes. Each factor is a torsor over the corresponding Picard variety under the
smooth connected group $\Res_{D/\CC}(\Gm\times D)/\Gm$ of dimension $d-1$. Since
each Picard variety has dimension $g$, it follows that $S$ is smooth and
irreducible of dimension
\[
  r_0=(g-1+d)\rk G>0.
\]
For each character $\beta$ of $T$, let $L_\beta$ denote the line bundle on
$X\times S$ associated with the universal framed $T$-bundle via $\beta$. We use
the same notation for its restriction to any fiber of $X\times S\to S$.

Let $W$ be the stack of $B^-$-bundles framed along $D$ whose associated framed
$T$-bundles belong to $S$. The quotient homomorphism $B^-\to T$ induces a natural
projection $W\to S$, while extension of structure group along the inclusions
$T\subset B^-\subset G$ defines morphisms
\[
  S\xrightarrow{z}W\xrightarrow{a}Y.
\]
Since the composite $T\hookrightarrow B^-\twoheadrightarrow T$ is the identity,
$z$ is a section of the projection $W\to S$. The composite $a\circ z$ parametrizes
the split framed $G$-bundles constructed above, all of which lie outside $Z_0$.

\begin{lemma}\label{chartlemma}
After replacing $S$ by a nonempty affine open subscheme, the
following assertions hold.
\begin{enumerate}
\item The morphism $a:W\to Y$ is smooth. Moreover, there is an isomorphism
$W\iso S\times\A^m$ over $S$ that identifies $z$ with the zero section. Let
$A=T_{W/Y}$ be the relative tangent bundle of $a$, and let $q:X\times S\to S$ be
the projection. Then
\[
  z^*T_{W/S}\iso
  \bigoplus_{\beta>0}R^1q_*(L_{-\beta}(-D)),
  \qquad
  z^*A\iso
  \bigoplus_{\beta>0}q_*(L_\beta(-D)).
\]
The natural morphism $\rho:A\to T_W$ vanishes along the zero section.

\item Changing the framing by a regular dominant cocharacter of $T$ defines a
$\Gm$-action on $W$ over $S$. We may choose the isomorphism in (1) so that the
coordinate functions $u_1,\ldots,u_m$ on $\A^m$ are homogeneous of strictly
positive weights. The induced action on $z^*A$ also has strictly positive weights.

\item Let $h=\rk A$. The dual of $\rho$ defines a morphism
\[
  \mu:T^*W\longrightarrow A^\vee,\qquad
  (w,\zeta)\longmapsto \zeta\circ\rho_w.
\]
We may choose a homogeneous frame $e_1,\ldots,e_h$ of $A$ and \'etale coordinates
on $S$. Let $\xi$ and $\eta$ denote the cotangent coordinates along $S$ and
$\A^m$, respectively. For $w=(s,u)$ and $\zeta=(\xi,\eta)\in T_w^*W$, the
components of $\mu$ are given by
\begin{equation}\label{mu}
  \mu_i(w,\zeta)
  =\langle\zeta,\rho_w(e_i(w))\rangle
  =\ell_i(u,\xi)+\sum_{j=1}^m b_{ij}(u)\eta_j,
  \qquad 1\leq i\leq h.
\end{equation}
Each $\ell_i$ is a linear form in $\xi$ with coefficients in
$\Gamma(S,\OO_S)[u_1,\ldots,u_m]$. The polynomials $b_{ij}$ belong to
the same ring.

Over the field $F=\CC(S)(\xi)$, the polynomials $\ell_1,\ldots,\ell_h$ extend to a
polynomial coordinate system on $\A^m_F$ centered at the origin.
\end{enumerate}
\end{lemma}

\begin{proof}
We construct $W$ from $S$ using the root height filtration of the unipotent
radical of $B^-$ as in \cite[proof of Proposition~11.1.4(c)]{DG}. Each successive
quotient is a vector group on which $B^-$ acts through $T$. The framing replaces
each root line $L_{-\beta}$ by $L_{-\beta}(-D)$. Since these line bundles have
negative degree, their cohomology is concentrated in degree one. By cohomology and
base change, the lifts at height $k$ form a torsor under the pullback from $S$ of
the vector bundle $\bigoplus_{\operatorname{ht}(\beta)=k}R^1q_*(L_{-\beta}(-D))$.

The fiber of $a$ over a framed $G$-bundle parametrizes its $B^-$-reductions
compatible with the framing along $D$ and inducing framed $T$-bundles in $S$. At
such a reduction $E_{B^-}$, the relative tangent and obstruction spaces of $a$ are
the cohomology groups of $(\g/\mathfrak b^-)_{E_{B^-}}(-D)$ in degrees zero and
one, respectively. This vector bundle admits a filtration with successive
quotients $L_\beta(-D)$ for $\beta>0$. By our choice of $\lambda$, each quotient
has degree greater than $2g-2$ and hence has vanishing first cohomology. Thus the
obstruction space vanishes and $a$ is smooth.

At $E_{B^-}$, the map $\rho$ is the connecting homomorphism associated with the
short exact sequence
\[
  0\longrightarrow (\mathfrak b^-)_{E_{B^-}}(-D)
  \longrightarrow \g_{E_{B^-}}(-D)
  \longrightarrow (\g/\mathfrak b^-)_{E_{B^-}}(-D)
  \longrightarrow 0.
\]
Along $z$, the structure group reduces to $T$. The root decomposition therefore
gives both isomorphisms in~(1) and splits the above sequence.
In particular, $z^*\rho=0$.

Fix a regular dominant cocharacter $\gamma:\Gm\to T$ and let $\Gm$ act on $W$ by
$t\cdot\phi=\gamma(t)\phi$. This action is trivial on $S$, since the change of
framing is induced by an automorphism of the underlying $T$-bundle. For each
positive root $\beta$, set $w_\beta=\langle\beta,\gamma\rangle>0$. Conjugation by
$\gamma(t)$ induces weights $-w_\beta$ and $w_\beta$ on the corresponding summands
of $z^*T_{W/S}$ and $z^*A$, respectively. With the convention
$(t\cdot f)(w)=f(t^{-1}\cdot w)$, the coordinate functions dual to the negative
root directions have weight $w_\beta$.

Each successive torsor admits an equivariant section, since its base is affine by
induction and taking $\Gm$-invariants is exact. After shrinking $S$ to trivialize
the bundles $R^1q_*(L_{-\beta}(-D))$, we obtain an equivariant isomorphism
$W\iso S\times\A^m$. This isomorphism identifies $z$ with the zero section, since
the origin is the unique fixed point in each fiber. This proves~(1) and~(2).

After shrinking $S$ further, we may choose \'etale coordinates on $S$ and a
homogeneous frame of $z^*A$. Since $W$ is affine, we can lift this frame to
homogeneous sections $e_1,\ldots,e_h$ of $A$. The open subset on which these
sections form a basis is $\Gm$-invariant and contains the zero section. It is
therefore all of $W$, since every orbit closure meets the zero section. Evaluating
$(\xi,\eta)$ on $\rho(e_i)$ gives \eqref{mu}, with coefficients in
$\Gamma(W,\OO_W)=\Gamma(S,\OO_S)[u_1,\ldots,u_m]$.

We now show that the linear parts of the $\ell_i$ in $u$ are linearly independent
over $F$. Since $z^*\rho=0$, differentiating the $S$-component of $\rho$ at $u=0$
defines a pairing $z^*A\tens z^*T_{W/S}\to T_S$. Under the identification
$T_sS=H^1(X,\ft(-D))$, its restriction to the summands indexed by positive roots
$\beta$ and $\delta$ is given by
\begin{equation}\label{bracket}
  \begin{aligned}
    H^0(X,L_\beta(-D))\tens H^1(X,L_{-\delta}(-D))
    &\longrightarrow H^1(X,\ft(-D)),\\
    v\tens e&\longmapsto\pm\operatorname{pr}_{\ft}[v,e].
  \end{aligned}
\end{equation}

To verify \eqref{bracket}, represent $e$ by a cocycle $(e_{ij})$ and deform the
split transition functions by the factors $1+\epsilon e_{ij}$, where
$\epsilon^2=0$. Extend $v$ to a section of $A$ along this deformation and choose
local representatives in the positive root spaces. Their first-order corrections
have zero toral projection, so only the conjugation term $\pm\epsilon[e_{ij},v]$
contributes to the toral component of the connecting cocycle. This gives
\eqref{bracket} via the inclusion $\ft(-2D)\hookrightarrow\ft(-D)$.

Only opposite roots contribute to \eqref{bracket}, and
$[\g_\beta,\g_{-\beta}]=\CC\beta^\vee$. By Serre duality, contraction with the
generic covector $\xi\in H^0(X,\omega_X(D))\tens\ft^*$ therefore gives, up to
nonzero scalars, the direct sum of the maps
\begin{equation}\label{mult}
  H^0(X,L_\beta(-D))
  \longrightarrow H^0(X,L_\beta\tens\omega_X(D)),
  \qquad v\longmapsto v\langle\xi,\beta^\vee\rangle.
\end{equation}
Since $h^0(X,\omega_X(D))=g-1+d>0$, a generic $\xi$ pairs nontrivially with every
coroot. Each map in \eqref{mult} is therefore injective. The resulting map sends
the frame vectors $z^*e_i$ to the linear parts of the $\ell_i$ in $u$, proving
their linear independence over $F$.

Finally, since $\rho$ is equivariant and $\Gm$ acts trivially on $S$, each
$\ell_i$ has the same positive weight as $e_i$. We complete the linear parts of
the $\ell_i$ to a homogeneous linear coordinate system over $F$. Since all weights
are positive, every nonlinear term of $\ell_i$ involves only coordinates of
strictly smaller weight. We may therefore replace the linear part of each $\ell_i$
by $\ell_i$ itself and recover the original coordinates successively in order of
increasing weight. The resulting polynomials form a coordinate system centered at
the origin. This proves~(3).
\end{proof}

Since $a$ is smooth, its image is a nonempty open substack of $Y$ and hence meets
the dense open $U$. By our choice of $\lambda$, all the split bundles parametrized
by $a\circ z$ lie outside $Z_0$. Both properties remain valid after shrinking $S$
to any nonempty affine open subscheme.

Since $W$ and $Z_0$ are quasi-compact, Lemma~\ref{boundedopens} gives a bounded
open substack $Z\subset Y$ containing $a(W)\cup Z_0$.

\section{Detection by the split section}

Consider the chart $S\xrightarrow{z}W\xrightarrow{a}Z$ constructed in
\S\ref{chart}. Although the split bundles parametrized by $S$ lie outside $Z_0$,
we will show that pullback along $a\circ z$ detects certain morphisms on $Z$ that
remain nonzero after localization on $U$.

Let $R_S=\Gamma(S,\cD_S)$ and let $Q_S$ be the division ring obtained by inverting
all nonzero elements of $R_S$. As in \S\ref{rank}, we define
$\loc_S(M)=Q_S\tens_{R_S}R\Gamma(S,M).$ By Lemma~\ref{orelocalization}, we may
compute $\loc_S(M)$ on any nonempty affine open subscheme of $S$.

\begin{proposition}\label{faith}
Let $V,V'$ be vector bundles on $Z$ pulled back from $p(Z)$, and let
$f:J_Z(V)\to J_Z(V')$ be a morphism such that $H^0\loc_U(f)\ne 0$. Then
$\loc_S((a\circ z)^!f)$ induces a nonzero map on cohomology.
\end{proposition}

We prove the proposition by comparing two filtrations on differential operators.
The first is the usual order filtration, while the second counts only derivatives
along $S$. The corresponding symbols of the Spencer differentials are given by the
polynomials $\mu_i$ and $\ell_i$, respectively.

We first construct a lift of $a^!f[-h]$ to the Spencer complexes whose principal
symbol is nonzero modulo $(\mu_1,\ldots,\mu_h)$. Assuming that the localized
pullback along $z$ induces zero on cohomology, we use Lemmas~\ref{cycles}
and~\ref{divide} to lower the $S$-order successively while keeping the total order
bounded. The Krull intersection theorem then forces the principal symbol to vanish
modulo $(\mu_1,\ldots,\mu_h)$, giving a contradiction.

\subsection{A lift with prescribed symbol}

After shrinking $S$, choose \'etale coordinates on $S$ and homogeneous frames of
$A,a^*V,a^*V'$. The latter two bundles carry natural equivariant structures since
they are pulled back from $p(Z)$. The morphism $f$ need not be equivariant. We
write elements of free left modules as rows, so that morphisms act by
matrices on the right.

By \S\ref{spencer}, $a^!f[-h]$ is a map of D-modules in degree zero. We first
check that it is nonzero. By Lemma~\ref{orelocalization}, $f$ is nonzero on every
nonempty affine open in $a(W)\cap U$. Over this intersection, shifted smooth
pullback agrees with ordinary pullback of the underlying $\OO$-modules. This
pullback is faithful because $a^{-1}(U)\to a(W)\cap U$ is faithfully flat.

Since $W$ is affine, we work on global sections. Choose a lift
$P_0:C_V^0\to C_{V'}^0$ of $a^!f[-h]$ such that each row has minimal order modulo
the relations of the target module. Put $n=\ord P_0$ and $p=\sigma_n(P_0)$. If
every row of $p$ vanished on the zero scheme $M$ of $\mu$, strictness of the
Spencer resolution in \S\ref{spencer} would allow us to subtract boundaries from
the rows of order $n$ in $P_0$ and thereby lower their order.
Minimality therefore implies
\begin{equation}\label{nonvan}
  p\ne 0\pmod{(\mu_1,\ldots,\mu_h)}.
\end{equation}

Let $d_j$ and $d'_j$ denote the differentials from degree $-j$ to degree $-j+1$ in
$C_V^\bullet$ and $C_{V'}^\bullet$, respectively. We claim that $P_0$ extends to a
morphism of complexes $C_V^\bullet\to C_{V'}^\bullet$ whose components
$P_j:C_V^{-j}\to C_{V'}^{-j}$ satisfy
\[
  \ord P_j\leq n,\qquad
  \sigma_n(P_j)=\id_{\ex^j A}\tens p,
  \qquad 0\leq j\leq h.
\]

Suppose that $P_0,\ldots,P_{j-1}$ have been constructed. In the chosen frames, let
$\widetilde P_j$ be the block diagonal matrix with $\binom{h}{j}$ copies of $P_0$.
Then $\sigma_n(\widetilde P_j)=\id_{\ex^j A}\tens p$. Set
$R_j=d_jP_{j-1}-\widetilde P_jd'_j.$ Since the associated graded differentials are
Koszul differentials for the same sequence $\mu_1,\ldots,\mu_h$, the terms of
order $n+1$ cancel. Thus $\ord R_j\leq n$.

For $j>1$, the induction hypothesis gives $R_jd'_{j-1}=0$. For $j=1$, the rows of
$R_1$ lie in the kernel of the augmentation because $P_0$ lifts $a^!f[-h]$. By
exactness and strictness of the target Spencer complex, there exists a matrix
$Q_j$ such that $R_j=Q_jd'_j,\; \ord Q_j\leq n-1.$ Setting
$P_j=\widetilde P_j+Q_j$ gives the required chain map identity without changing
the principal symbol. This completes the induction.

In particular, using the same generator of $\ex^h A$ for the source and
target, we obtain
\begin{equation}\label{topsymbol}
  \sigma_n(P_h)=p.
\end{equation}
The resulting chain map represents $a^!f[-h]$, since it induces the prescribed
morphism on degree-zero cohomology.

\subsection{Distributions along the section}\label{transfer}
For a complex $M$ of left $\cD_W$-modules, the extraordinary pullback along the
zero section $z:S\hookrightarrow W$ is given by
\[
  z^!M\iso
  \bigl(\cD_{S\to W}\tens^{\mathbf L}_{z^{-1}\cD_W}
  z^{-1}M\bigr)[-m],
\]
where $\cD_{S\to W}=\OO_S\tens_{z^{-1}\OO_W}z^{-1}\cD_W$ is the transfer bimodule
\cite[Definition~1.3.1, \S1.5 following Remark~1.5.10 and
Proposition~1.5.14(ii)]{HTT}. We apply this formula to the Spencer complexes in
\eqref{sp} and omit the common shift $[h-m]$.

Let $K=Q_S$ and let $\mathcal W_m$ denote the Weyl algebra over $\CC$ in the
variables $u_1,\ldots,u_m$. The product decomposition $W\iso S\times\A^m$ gives
$\Gamma(W,\cD_W)\iso R_S\tens_{\CC}\mathcal W_m.$ Taking global sections of the
transfer bimodule gives the quotient of $\Gamma(W,\cD_W)$ by the right ideal
$\sum_j u_j\Gamma(W,\cD_W)$. The monomials in the normal derivatives form an
$R_S$-basis of this quotient. Thus after localization over $S$ each free summand
of rank one becomes $\Delta=K[\eta_1,\ldots,\eta_m].$ Here $\eta_j$ represents the
class of $\partial_{u_j}$. Thus $\Delta$ is a left $K$-vector space and a right
module over $\mathcal A=K\tens_{\CC}\mathcal W_m$. The right action of $K$ is
coefficientwise, and the Weyl relations give
\begin{equation}\label{distribution}
  \delta\cdot u_j=\partial_{\eta_j}\delta,\qquad
  \delta\cdot\partial_{u_j}=\eta_j\delta.
\end{equation}
Each element $\delta=\sum_J a_J\eta^J$ of $\Delta$ defines a $K$-valued linear
functional on $\CC[u_1,\ldots,u_m]$ by
\[
  \delta(f)=\sum_J a_J(\partial_u^J f)(0).
\]
We refer to these functionals as finite distributions supported at $u=0$.

The matrices $d_j,d'_j,P_j$ over $\mathcal A$ act on row vectors with entries in
$\Delta$ by right multiplication. We use the same notation for the resulting maps.

The formula $\ord(PQ^{-1})=\ord P-\ord Q\;(P,Q\ne0)$ gives a well-defined
extension of the order filtration from $R_S$ to $K$. The associated graded ring
$\gr K$ is obtained from $\gr R_S$ by inverting all nonzero homogeneous elements.
In the cotangent coordinates $\xi_1,\ldots,\xi_{r_0}$ on $S$, set
\[
  F_0=\CC(S)(\xi_2/\xi_1,\ldots,\xi_{r_0}/\xi_1).
\]
Then $\gr K=F_0[\xi_1,\xi_1^{-1}]$, and its fraction field is
$F=F_0(\xi_1)=\CC(S)(\xi)$. We filter $\Delta$ by the maximum order of the
coefficients in $K$, assigning order zero to each $\eta_j$. By \eqref{mu} and
\eqref{distribution}, the degree-one symbols of the differentials form the Koszul
complex for the polynomials $\ell_i$ acting on distributions. The terms arising
from normal derivatives, the action on the coefficient bundle, and the Lie bracket
all have $S$-order at most zero.

Consider the complex obtained from $C_V^\bullet$ by pullback along $z$ and
localization over $S$. With the common shift omitted, this complex begins in
degree $-h$. We denote its cohomology in this degree by $R=\ker d_h$. Thus $R$
consists of row vectors $v$ with entries in $\Delta$ satisfying $vd_h=0$.

\begin{lemma}\label{cycles}
Equip $R$ with the filtration induced by the $S$-order. The inclusion
$R\hookrightarrow\Delta^{\oplus\rk V}$ induces an isomorphism
\[
  F\tens_{\gr K}\gr R
  \xrightarrow{\sim}
  \left\{
  v\in F[\eta_1,\ldots,\eta_m]^{\oplus\rk V}
  \;\middle|\;
  v\cdot\ell_i=0 \text{ for all } 1\leq i\leq h
  \right\}.
\]
\end{lemma}

\begin{proof}
Since $R=\ker d_h$ carries the induced filtration, $F\tens_{\gr K}\gr R$ embeds
into the kernel of the first differential of the associated graded complex over
$F$. It remains to prove surjectivity.

By Lemma~\ref{chartlemma}, we may take $\ell_1,\ldots,\ell_h$ as the first $h$
coordinates on $\A^m_F$. Since the change of coordinates fixes the origin, it
preserves every power of the maximal ideal there and hence induces a change of
variables on finite distributions. By \eqref{distribution}, these coordinates act
by differentiation in the corresponding variables. Since differentiation on $F[t]$
is surjective with kernel $F$, taking tensor products of the one-variable Koszul
complexes shows that the associated graded complex is exact outside degree $-h$.
Its cohomology in degree $-h$ consists of rows of finite distributions on
\[
  L=V(\ell_1,\ldots,\ell_h)\subset\A^m_F
\]
supported at the origin.

The Spencer complex is $\Gm$-equivariant by functoriality, since $V$ is pulled
back from $p(Z)$. The action on $K$ is trivial, while all the variables $\eta_j$
have strictly negative weights. Consequently, each weight space is
finite-dimensional over $K$, and the preceding exactness holds separately
in each weight.

Fix a weight and let $D_j$ denote the matrix of $d_j$ in the corresponding
monomial bases. Its entries have $S$-order at most one. Let $\overline D_j$ denote
its degree-one part in the associated graded complex. We have
$\rk_K D_j\geq\rk_F\overline D_j.$ Indeed, given a nontrivial relation among rows
of $D_j$, we multiply it on the left by the inverse of a coefficient of maximal
order. All coefficients then have order at most zero, and one equals $1$. Passing
to degree one gives a nontrivial relation among the corresponding rows of
$\overline D_j$.

At each term other than the first, the ranks of the two adjacent differentials
over $F$ add up to the dimension of that term by exactness. The corresponding
ranks over $K$ add up to at most the same dimension. Hence equality holds in the
preceding inequality for every $j$. In particular,
\[
  \dim_K\ker D_h=\dim_F\ker\overline D_h.
\]

We apply Gaussian elimination to a matrix whose rows form a basis of $\ker D_h$,
choosing at each step a pivot of maximal order in the current row and normalizing
it to $1$ by left multiplication.

The resulting basis vectors have order zero, and their degree-zero classes are
linearly independent over $F$, since the submatrix formed by the pivot columns is
upper triangular with diagonal entries equal to $1$. These classes belong to
$\ker\overline D_h$ and therefore form a basis by the equality of dimensions
above. Taking the direct sum over all weights proves the lemma.
\end{proof}

\subsection{Comparison of the filtrations}
Every $P\in\mathcal A$ can be written uniquely in the form
$P=\sum_J a_J(u)\partial_u^J$, where $a_J(u)\in K[u]$. We define the order of a
polynomial in $K[u]$ to be the maximum of the orders of its coefficients, with
$\ord 0=-\infty$. The $S$-order and the total order of $P$ are defined by
\[
  \ord_S P=\max_J\ord a_J,\qquad
  \ord_{\mathrm{tot}}P=\max_J(\ord a_J+|J|).
\]
Both definitions extend to matrices by taking the maximum of the orders of their
entries. In either case, the order of a product is at most the sum of the orders
of its factors.

The associated graded algebras for the $S$-order and the total order are
$(\gr K)\tens_{\CC}\mathcal W_m$ and $(\gr K)[u,\eta]$, respectively. We denote
the corresponding projections onto the graded components of degree $n$ by
$\sigma_n^S$ and $\sigma_n^{\mathrm{tot}}$.

For $1\leq i\leq h$, let $C_i$ denote the block of columns of $d_h$ corresponding
to the basis vector $e_1\wedge\cdots\wedge\widehat{e_i}\wedge\cdots\wedge e_h$ of
$\ex^{h-1}A$. We choose the sign of each block so that
\[
  \sigma_1^S(C_i)=\ell_i\,\id,\qquad
  \sigma_1^{\mathrm{tot}}(C_i)=\mu_i\,\id.
\]
Since $R=\ker d_h$, we have $RC_i=0$ for every $i$. Consequently, replacing a
matrix $P$ by $P-\sum_i C_iQ_i$ leaves its action on $R$ unchanged. We will use
this observation to lower the $S$-order of $P$ while keeping its
total order bounded.

\begin{lemma}\label{divide}
Let $P$ be a nonzero matrix over $\mathcal A$ such that $RP=0$. Suppose that
$\ord_S P=l$ and $\ord_{\mathrm{tot}}P\leq n$. Then there exist matrices
$Q_1,\ldots,Q_h$ over $\mathcal A$, each of total order at most $n-1$, such that
the matrix $P'=P-\sum_{i=1}^h C_iQ_i$ satisfies
\[
  RP'=0,\qquad \ord_S P'<l,\qquad
  \ord_{\mathrm{tot}}P'\leq n.
\]
\end{lemma}

\begin{proof}
Write $P=\sum_J a_J(u)\partial_u^J$ and put $P^{[l]}=\sigma_l^S(P)$. For $v\in R$
of order $b$, the degree-$(b+l)$ component of $vP=0$ gives $\sigma_b(v)P^{[l]}=0$.
By Lemma~\ref{cycles}, we obtain $\delta P^{[l]}=0$ for every row $\delta$ of
finite distributions on $L$ supported at the origin.

For every column $f$ of polynomials in $F[u]$, \eqref{distribution} gives
$\langle\delta,P^{[l]}f\rangle =\langle\delta P^{[l]},f\rangle=0$. Since $L$ is an
affine space by Lemma~\ref{chartlemma}, its polynomial functions are determined by
their derivatives at the origin. Hence each entry of $P^{[l]}$ maps $F[u]$ into
the ideal $(\ell_1,\ldots,\ell_h)$. Applying these operators to $u^J$ shows by
induction on $|J|$ that the entries of $\sigma_l^S(a_J)$ belong to the same ideal.
Indeed, the terms involving fewer than $|J|$ derivatives already belong to the
ideal, and the remaining contribution is $J!\,\sigma_l^S(a_J)$.

Since $\xi_1^{-l}\sigma_l^S(a_J)$ and $\xi_1^{-1}\ell_i$ have coefficients in
$F_0$, faithful flatness of $F$ over $F_0$ gives
$\sigma_l^S(a_J)=\sum_i\ell_i q_{iJ}$, where the entries of $q_{iJ}$ belong to
$\xi_1^{l-1}F_0[u]$. Since $\ord_{\mathrm{tot}}P\leq n$, only indices with
$|J|\leq n-l$ contribute to $P^{[l]}$. For these indices, choose lifts
$\widetilde q_{iJ}$ over $K[u]$ of order at most $l-1$ and set
$Q_i=\sum_{|J|\leq n-l}\widetilde q_{iJ}\partial_u^J$. Then
$\ord_{\mathrm{tot}}Q_i\leq n-1$.

Since $\sigma_1^S(C_i)=\ell_i\,\id$, we have $\sigma_l^S(\sum_i C_iQ_i)=P^{[l]}$.
Thus $P'=P-\sum_i C_iQ_i$ satisfies $\ord_S P'<l$. The remaining assertions follow
from $RC_i=0$ and $\ord_{\mathrm{tot}}C_i\leq1$.
\end{proof}

\begin{proof}[Proof of Proposition~\ref{faith}]
Suppose that $\loc_S((a\circ z)^!f)$ induces the zero map on cohomology. After we
omit the common shift $[h-m]$, both complexes begin in degree $-h$. In this degree
the map on cohomology is the restriction of $P_h$ to $R=\ker d_h$, with values in
$\ker d'_h$. Hence $RP_h=0$.

Fix $N\geq1$. Starting with $P_h$, apply Lemma~\ref{divide} $N$ times, stopping if
the remainder is zero. The remainder has $S$-order at most $n-N$ and total order
at most $n$. Each term of total order $n$ therefore contains at least $N$ normal
derivatives, so its symbol belongs to $(\eta_1,\ldots,\eta_m)^N$. The total symbol
of degree $n$ of each subtracted product $C_iQ_i$ is a multiple of $\mu_i$. Since
localization preserves the total symbol by the order formula for $K$,
\eqref{topsymbol} gives the entrywise inclusion
\begin{equation}\label{adic}
  p\in(\mu_1,\ldots,\mu_h)+(\eta_1,\ldots,\eta_m)^N
  \quad\text{in }F[u,\eta]\quad\text{for every }N.
\end{equation}

By Lemma~\ref{moment}, the symbol ring modulo $(\mu)$ is a domain before
localization. Evaluation at $u=\eta=0$ kills every $\mu_i$ and restricts to the
identity on the ring of base symbols. Hence localization at the nonzero base
symbols is injective. In particular, $B=F[u,\eta]/(\mu)$ is a domain and the image
of $p$ in $B$ is nonzero by \eqref{nonvan}. The ideal $\mathfrak m=(u,\eta)B$ is
maximal, with residue field $F$. By \eqref{adic}, the image of each entry of $p$
belongs to $\bigcap_{N\geq1}\mathfrak m^N B_{\mathfrak m}$, which vanishes by the
Krull intersection theorem. Since $B\to B_{\mathfrak m}$ is injective, this
contradicts the nonvanishing of $p$ in $B$.
\end{proof}

\section{Proof of the main theorem}\label{conclusion}

\subsection{Failure of compact generation}\label{sec:compactproof}

\begin{proof}[Proof of Theorem~\ref{rankmain}]
Suppose that $\loc_U(C)\ne0$ for some $C\in\DM(Y)^c$. Choose $Z_0$ as in
Lemma~\ref{compactvanishing}. Section~\ref{chart} gives a diagram
$S\xrightarrow{z}W\xrightarrow{a}Z$ with $Z\supseteq Z_0$ and
$(a\circ z)(S)\cap Z_0=\varnothing$. Since $S$ is reduced, $a\circ z$ factors
through the reduced closed complement of $Z_0$ in $Z$. Thus for
$M=\DD_Z(C|_Z)$ we have
\[
  (a\circ z)^!M=0 \qquad\text{and}\qquad \loc_U(M)\ne0.
\]
Lemma~\ref{compactvanishing} gives the vanishing on $S$, and Lemma~\ref{localdual}
gives the nonvanishing on $U$. Applying Lemma~\ref{detect} to $\id_M$, we obtain a
morphism between induced D-modules that factors through a shift of $M$ and acts
nontrivially on $H^0\loc_U$. Its extraordinary pullback to $S$ vanishes because
$(a\circ z)^!M=0$. This contradicts Proposition~\ref{faith}.
\end{proof}

As we saw in the introduction, Theorem~\ref{rankmain} implies that $\DM(Y)$ is not
compactly generated. Since $Y$ is open and closed in $\Ys$, restriction to $Y$ is
essentially surjective and preserves both compact objects and colimits. A set of
compact generators of $\DM(\Ys)$ would therefore restrict to a set of compact
generators of $\DM(Y)$.

\subsection{Failure of dualizability}\label{sec:dualproof}
To rule out dualizability, we strengthen Theorem~\ref{rankmain} by considering
compact morphisms. Their sources and targets need not be compact.

Recall from \cite[Definition~2.37]{Ef} that a morphism $f:A\to B$ is
\emph{compact} if, for every filtered diagram $(L_i)_{i\in I}$ and every morphism
$B\to\colim_i L_i$, the composite $A\to B\to\colim_i L_i$ factors through some
$L_i$ in the homotopy category. Throughout this subsection, we consider the
vanishing of morphisms in the homotopy category.

\begin{proposition}\label{three}
Let $A_1\xrightarrow{f_2}A_2\xrightarrow{f_3}A_3$ be two compact morphisms in
$\DM(Y)$. Then $H^j\loc_U(f_3f_2)=0$ for every $j$.
\end{proposition}

\begin{proof}
We first claim that there exists a bounded open $Z_0\supseteq U$ such that
\begin{equation}\label{uniform}
  gf_2=0\qquad\text{for every }g:A_2\to L
  \text{ with }L|_{Z_0}=0.
\end{equation}
Otherwise, choose an increasing cofinal sequence of bounded opens $Z_n\supseteq U$
as in Lemma~\ref{boundedopens} and maps $g_n:A_2\to L_n$ with $L_n|_{Z_n}=0$ and
$g_nf_2\ne0$. The family $(L_n)$ is locally finite, so
$\bigoplus_n L_n\iso\prod_n L_n$ by \cite[Corollary~2.3.3]{DG}. Compactness of
$f_2$ forces the composite $A_1\to A_2\to\prod_n L_n$ to factor through a finite
sum, contradicting our choice of the $g_n$.

Choose $S\xrightarrow{z}W\xrightarrow{a}Z$ as in the proof of
Theorem~\ref{rankmain}, and let $k:Z\hookrightarrow Y$ be the inclusion. Since
$k_*$ is continuous \cite[\S2.3.4]{DG}, restriction to $Z$ preserves compact
morphisms by adjunction. Since $\DM(Z)$ is compactly generated, we may write
$A_3|_Z$ as a filtered colimit of compact objects. Applying compactness of
$f_3|_Z$ to the identity of $A_3|_Z$ gives a factorization
$A_2|_Z\to B_3\to A_3|_Z$ with $B_3$ compact.

Suppose that $H^j\loc_U(f_3f_2)\ne0$ for some $j$. Write $A_1|_Z$ as a filtered
colimit of compact objects. Since $H^j\loc_U$ preserves filtered colimits, a class
with nonzero image comes from some term $B_1$. Thus the composite
\[
  q:B_1\longrightarrow A_1|_Z\xrightarrow{f_2|_Z}
  A_2|_Z\longrightarrow B_3
\]
satisfies $H^j\loc_U(q)\ne0$.

By Lemma~\ref{localdual}, $\DD_Z q$ also acts nontrivially on localized
cohomology. Lemma~\ref{detect} gives a morphism between induced D-modules that
factors through a shift of $\DD_Z q$ and acts nontrivially on $H^0\loc_U$.
Proposition~\ref{faith} therefore implies that
$H^r\loc_S((a\circ z)^!\DD_Z q)\ne0$ for some $r$.

Let $i:Z\setminus Z_0\hookrightarrow Z$ be the reduced closed complement and write
$a\circ z=i\circ t$. By \cite[Theorem~8.1.1]{Fin}, $i^!\DD_Z B_3$ is a filtered
colimit of compact objects. Since $H^r\loc_S t^!$ preserves filtered colimits,
some compact object $P$ admits a morphism $P\to i^!\DD_Z B_3$ whose composite with
$i^!\DD_Z q$ is nonzero. By adjunction, the composite
$i_*P\to\DD_Z B_3\to\DD_Z B_1$ is nonzero.

Since $i^!$ is continuous, $i_*P$ is compact. Verdier duality therefore gives a
nonzero composite
\[
  B_1\xrightarrow{q}B_3\longrightarrow\DD_Z i_*P.
\]
By adjunction, the composite $A_2|_Z\to B_3\to\DD_Z i_*P$ corresponds to a
morphism $g:A_2\to k_*\DD_Z i_*P$. Since Verdier duality commutes with restriction
to open substacks, $\DD_Z i_*P$ vanishes on $Z_0$, and hence so does
$k_*\DD_Z i_*P$. It follows from \eqref{uniform} that $gf_2=0$. Restricting to $Z$
and precomposing with $B_1\to A_1|_Z$ shows that the above composite is zero, a
contradiction.
\end{proof}

\begin{proof}[Completion of the proof of Theorem~\ref{main}]
Since $\DM(Y)$ is a retract of $\DM(\Ys)$, it suffices to rule out dualizability
of $\cC=\DM(Y)$. Suppose that $\cC$ is dualizable. The category of complexes of
$\CC$-vector spaces is rigid, since its unit is compact and its compact objects
are dualizable and generate it. Thus $\CC$-linear dualizability implies
dualizability of the underlying presentable stable category by
\cite[Proposition~1.12(iii)]{EfLim} (see also
\cite[Chapter~1, Proposition~9.4.4 and \S10.4.3]{GRII}). By the retract criterion
\cite[Proposition~2.3]{Ef}, there are continuous functors
\[
  \cC\xrightarrow{E}\mathcal B\xrightarrow{P}\cC,
  \qquad P\circ E\iso\id_{\cC},
\]
with $\mathcal B$ compactly generated.

We claim that every object $A$ of $\cC$ is a filtered colimit of objects whose
structure maps to $A$ are compact morphisms. Write $E(A)\simeq\colim_i b_i$ with
each $b_i$ compact in $\mathcal B$. Since $P$ is continuous, we have
$A\simeq\colim_i P(b_i)$. Given a map $A\to\colim_j L_j$ to a filtered colimit,
compactness of $b_i$ implies that the composite
\[
  b_i\longrightarrow E(A)\longrightarrow\colim_j E(L_j)
\]
factors through some $E(L_j)$. Applying $P$, we see that
$P(b_i)\to A\to\colim_j L_j$ factors through $L_j$, as required.

Since $H^0\loc_U$ commutes with filtered colimits, every class in $H^0\loc_U(A)$
lifts along a compact morphism into $A$. Lifting
$1\in H^0\loc_U(j_{U,*}\cD_U)=Q_U$ twice, we obtain compact morphisms
\[
  A_1\xrightarrow{f_2}A_2\xrightarrow{f_1}j_{U,*}\cD_U
\]
and a class $\xi\in H^0\loc_U(A_1)$ such that $H^0\loc_U(f_1\circ f_2)(\xi)=1$.
This contradicts Proposition~\ref{three}.
\end{proof}

\subsection{Consequences for level structures}

\begin{corollary}
Under the hypotheses of Theorem~\ref{main}, if $H\subset G_D$ is a finite
subgroup, then $\DM([\Ys/H])$ is neither compactly generated nor dualizable.
\end{corollary}
\begin{proof}
Let $p:\Ys\to[\Ys/H]$ be the finite \'etale torsor and let
$F:\DM([\Ys/H])\to\DM(Y)$ be $p^!$ followed by restriction to $Y$. Its right
adjoint, extension by zero followed by $p_*$, is continuous by
\cite[\S\S6.1.7--6.1.9]{Fin}. Hence $F$ preserves compact morphisms.

Let $A$ be the extension by zero of $j_{U,*}\cD_U$ to $\Ys$. By finite \'etale
base change, we have
\[
  p^!p_*A\simeq\bigoplus_{h\in H}h^!A.
\]
Since the summand corresponding to the identity element of $H$ is $A$ itself,
$j_{U,*}\cD_U$ is a direct summand of $F(p_*A)$. Hence $Q_U$ is a direct summand
of $H^0\loc_U F(p_*A)$, and $1\in Q_U$ determines a nonzero class in
$H^0\loc_U F(p_*A)$.

Suppose that $\DM([\Ys/H])$ is dualizable. Since $H^0\loc_U F$ commutes with
filtered colimits, we may lift this class twice along compact morphisms as in the
proof of Theorem~\ref{main}. Applying $F$ gives two compact morphisms in $\DM(Y)$
whose composite induces a nonzero map on $H^0\loc_U$, contradicting
Proposition~\ref{three}. Thus $\DM([\Ys/H])$ is not dualizable and hence cannot be
compactly generated.
\end{proof}

We use the construction of \cite[\S3.4.1]{AG} for ordinary D-modules. Since every
open level subgroup contains a principal congruence subgroup, the latter form a
cofinal system under reverse inclusion.

\begin{corollary}\label{formallevel}
Suppose that $G^{\mathrm{der}}\ne 1$ and fix a nonempty finite set $S$ of points
of $X$. Let $D$ range over the effective divisors on $X$ with support
$S$. Then the category
\[
  \colim_D\DM(\Bun_G(X,D))
\]
is neither compactly generated nor dualizable. Here the transition functors are
the extraordinary pullbacks along the forgetful morphisms
$p:\Bun_G(X,D')\to\Bun_G(X,D)$ for $D'\geq D$. The same conclusion holds if we use
the normalized pullbacks $p^*_{\dR}=p^![-2\dim p]$.
\end{corollary}

\begin{proof}
The shifts $[2\deg(D)\dim G]$ identify the two systems of pullbacks. It therefore
suffices to consider the normalized pullbacks.

Put $e=\dim G$. Increasing the multiplicity of a point $x$ from $n\geq1$ to $n+1$
gives a torsor $p$ under the vector group $\g\tens((t^n)/(t^{n+1}))$, where $t$ is
a local parameter at $x$. The normalized pullback $p^*_{\dR}=p^![-2e]$ is left
adjoint to $p_{\dR,*}$, which is continuous since $p$ is schematic and
quasi-compact \cite[\S\S6.1.7--6.1.9]{Fin}. By smooth base change, we may check
that the adjunction unit is an isomorphism after trivializing the torsor. This
follows from $H^\bullet_{\dR}(\A^e)=\CC$. Thus all transition functors are fully
faithful and have continuous right adjoints.

Fix $D$ and restrict to the cofinal subsystem of divisors $D'\geq D$. Write
$F_{D,D'}$ for the transition functor and $R_{D,D'}$ for its right adjoint. By
\cite[Proposition~1.7.5 and Remark~1.7.6]{DG}, the colimit identifies with the
limit along the right adjoints. For $D''\geq D'\geq D$, full faithfulness gives
\[
  R_{D',D''}F_{D,D''}
  \simeq R_{D',D''}F_{D',D''}F_{D,D'}
  \simeq F_{D,D'}.
\]
Hence each $A\in\DM(\Bun_G(X,D))$ determines a compatible family
$(F_{D,D'}(A))_{D'\geq D}$ in the limit.

Since colimits are computed componentwise, both the assignment
$A\mapsto(F_{D,D'}(A))_{D'\geq D}$ and evaluation at $D$ are continuous.
Evaluating this family at $D$ recovers $A$. Thus $\DM(\Bun_G(X,D))$ is a retract
of the colimit.

For $\deg D$ sufficiently large, this retract is not dualizable by
Theorem~\ref{main}. Since dualizability is preserved under retracts, the colimit
is not dualizable and hence cannot be compactly generated.
\end{proof}

\smallskip
\noindent\emph{Comparison with the full-level scheme.}
Put $\Ys_D=\Bun_G(X,D)$ and $\Ys_\infty=\varprojlim_D\Ys_D$. A trivialization on
the formal discs at the points of $S$ is equivalent to a compatible family of
trivializations along $D$. Thus $\Ys_\infty$ is the full-level scheme of
\cite[\S4.1.1]{Gai}.

Let $V\subset\Bun_G(X)$ be a quasi-compact open substack and let $V_D$ and
$V_\infty$ denote its inverse images in $\Ys_D$ and $\Ys_\infty$. Fix $x\in S$. By
\cite[Theorem~5.0.9]{W}, there is an integer $N$ depending on $V$ such that $V_D$
is a scheme of finite type whenever $D\geq Nx$. Indeed, adding the frames at the
other points is affine by \cite[Proposition~5.0.10]{W}. The transition maps are
affine, smooth and surjective. Thus $V_\infty$ is a quasi-compact quasi-separated
scheme, and \cite[Proposition~3.6.1]{Ras} gives
\[
  D^!(V_\infty)
  \iso \colim_{D,p^!}\DM(V_D)
  \iso \colim_{D,p^*_{\dR}}\DM(V_D)
  \iso \varprojlim_{D,p_{\dR,*}}\DM(V_D).
\]
The second equivalence uses the shifts in the proof of
Corollary~\ref{formallevel}. The colimit along $p^*_{\dR}$ is Gaitsgory's category
of D-modules on the placid scheme $V_\infty$
\cite[\S\S1.2.1, C.1.1 and C.2.1]{GWhit}. The last equivalence follows from
\cite[Proposition~1.7.5]{DG}. These equivalences are compatible with restriction
to smaller opens by base change \cite[\S6.1.7]{Fin}.

By quasi-compactness, every morphism from an affine scheme to $\Ys_\infty$ factors
through some $V_\infty$. For fixed $D$, the $V_D$ are cofinal among the
quasi-compact opens of $\Ys_D$, since the forgetful morphism $\Ys_D\to\Bun_G(X)$
is open. Taking the limit over $V$ and interchanging the two limits, we obtain, by
\cite[Remark~2.3.1]{Ras} and \cite[Lemma~2.3.2]{DG},
\[
  \begin{aligned}
    D^!(\Ys_\infty)
    &\iso \varprojlim_V\varprojlim_{D,p_{\dR,*}}\DM(V_D)
    \iso \varprojlim_{D,p_{\dR,*}}\varprojlim_V\DM(V_D)\\
    &\iso \varprojlim_{D,p_{\dR,*}}\DM(\Ys_D)
    \iso \colim_{D,p^!}\DM(\Ys_D).
  \end{aligned}
\]
The last equivalence is the one used in the proof of Corollary~\ref{formallevel}.

\smallskip
\noindent\emph{Remark.}
The definition of truncatability in \cite[\S0.6.3 and Definition~4.1.1]{DG}
assumes that the stack is locally of finite type. At full level the analogous
covering condition fails. Under the hypotheses of Corollary~\ref{formallevel},
$\Ys_\infty$ admits no cover by quasi-compact opens $j_i:U_i\hookrightarrow
\Ys_\infty$ such that each $j_i^!:D^!(\Ys_\infty)\to D^!(U_i)$ admits a left
adjoint $j_{i,!}$.

Suppose otherwise. The $V_\infty$ form a directed open cover, so each $U_i$
lies in some $V_\infty$ and descends to an open of some finite-type scheme
$V_D$ by \cite[Theorem~3.4.1(4)]{Ras}. The transition maps remain smooth,
affine and surjective after base change. Thus $U_i$ is placid and $D^!(U_i)$
is compactly generated \cite[Definition~4.2.1 and \S4.3, after (4.3.1)]{Ras}.

Each $j_i^!$ is continuous \cite[Notation~2.3.2]{Ras}, so $j_{i,!}$ preserves
compact objects \cite[Proposition~1.2.4]{DG}. The $j_i^!$ are jointly
conservative. Indeed, we may test vanishing on affine schemes over $\Ys_\infty$
\cite[Remark~2.3.1]{Ras}, where the induced cover admits a finite refinement
by principal opens. The claim follows by Zariski descent
\cite[Lemma~3.13.1]{Ras}. By adjunction,
the images of compact generators under the $j_{i,!}$ together generate
$D^!(\Ys_\infty)$, contradicting Corollary~\ref{formallevel}.

\smallskip
\noindent\emph{Remark (Tori).}
Suppose that $G=T$ is a torus. Since $T$ has no proper parabolic
subgroups, every $T$-bundle is semistable. Hence each degree
component of $\Bun_T(X)$ is quasi-compact
\cite[\S7.2.1 and the paragraph following Lemma~7.3.2]{DG}.
Its inverse image is QCA at finite level by affineness of $p$
and placid at full formal level by the comparison above.
The corresponding D-module categories are compactly generated by
\cite[Theorem~8.1.1]{Fin} and \cite[\S4.3, after (4.3.1)]{Ras},
respectively. These inverse images are open and closed, so extension
by zero is left adjoint to restriction. Thus $\Ys_D$ is truncatable
and the analogous covering condition holds for $\Ys_\infty$.
Extending compact generators from each piece by zero shows that
$\DM(\Ys_D)$ and $D^!(\Ys_\infty)$ are compactly generated
and hence dualizable \cite[\S1.5.3]{DG}.

\section*{AI disclosure}
A large language model was used to help develop some of the ideas in this
paper, check mathematical arguments, revise the exposition, and verify
references.

\end{document}